\documentclass[10pt,a4paper]{article}
\usepackage{amsmath, amssymb, amsthm, mathtools}
\usepackage{geometry}
\usepackage{indentfirst}
\usepackage{stmaryrd}
\usepackage{mathrsfs}
\usepackage{marvosym}

\numberwithin{equation}{section}   

\usepackage{enumitem}
\usepackage[colorlinks=true,linkcolor=blue,citecolor=blue,urlcolor=blue]{hyperref}
\newcommand{\blfootnote}[1]{%
	\begingroup
	\renewcommand{\thefootnote}{}%
	\footnote{#1}%
	\addtocounter{footnote}{-1}%
	\endgroup
}

\newtheorem{theorem}{Theorem}[section]

\newtheorem{corollary}[theorem]{Corollary}
\newtheorem{example}[theorem]{Example}
\newtheorem{remark}[theorem]{Remark}
\newtheorem{definition}[theorem]{Definition}
\newtheorem{proposition}[theorem]{Proposition}

\newcommand{\mathbbR}{\mathbb{R}}

\newcommand{\probabilityspace}{(\Omega,\mathcal{F},P)}

\newcommand{\mathcalR}{\mathcal{R}}
\title{On the distinction between stable compactness and conditional compactness}
\author{Tiexin Guo$^{1,*}$,  Xiaohuan Mu$^{2}$,  Enrico Pasqualetto$^{3}$,  Qiang Tu$^{2}$, \\and Guang Yang$^{1}$}
\date{}

\begin{document}
	
		\maketitle
		\begin{abstract}
			In recent work, we developed stable set theory within classical set theory, established basic results in stable topology, and developed the theory of stable compactness. Here we show that stable compactness differs from conditional compactness, which was developed within the nonclassical framework of conditional set theory. We also identify limitations in the theory of conditional compactness.
		\end{abstract}
		\noindent\textbf{Keywords:} stably finite sets; conditionally finite conditional sets; stable compactness; conditional compactness.

		\blfootnote{The first, second, fourth, and fifth authors were supported by the National Natural Science Foundation of China (Grant No.~12371141). The third author was supported by the Research Council of Finland (Grant No.~362898).\par
			* Corresponding author.}

		\section{Introduction}
		
		Random functional analysis arose from the idea of randomizing the spaces of classical functional analysis \cite{Guo1992,Guo1993,Guo2010,Guo2025}. An important recent advance in the field is the development of its fixed point theory \cite{Guo2020',Tu2026,Guo2025,Mu2025}. The theories of random sequential compactness \cite{Guo2025} and $L^0$-convex compactness \cite{Guo2021,Guo2020',Wu2022,Mu2025} were developed to address difficulties arising from noncompactness. In \cite{Guo2026}, we developed the theory of stable compactness. This theory brings random sequential compactness and $L^0$-convex compactness into a common framework that can be used to address a broader class of noncompactness problems in random functional analysis and its applications.

		Our starting point in \cite{Guo2026} was the notion of a stable set, introduced in \cite{Guo2024} within classical set theory. We first developed stable set theory by introducing tools such as the hereditary complement and the stable Axiom of Choice. We then used this theory to develop stable topology and stable compactness within the framework of general topology \cite{Kelley1975}.

	  Building on Guo's work on $\sigma$-stable sets \cite{Guo2010}, the work of Filipovi\'c et al.\ \cite{Filipovic2009}, and Boolean-valued analysis \cite{Kusraev1999}, Drapeau, Jamneshan, Karliczek, and Kupper introduced conditional sets in 2016 \cite{Drapeau2016}. Conditional sets can be viewed as a generalization of $\sigma$-stable sets within a nonclassical set theory. The authors introduced conditional set operations, including conditional union, intersection, and complement, and used them to develop conditional topology and conditional compactness.

	  In conditional set theory, the disjointness relation defined using conditional intersection or conditional complement is stronger than the ordinary disjointness relation in classical set theory. The use of conditional disjointness in defining conditional injectivity and the conditional Hausdorff property leads to difficulties. For example, a conditional function is induced by a stable function, but conditional injectivity as defined in \cite{Drapeau2016} (see Definition \ref{definition9.4}) differs from ordinary injectivity of the inducing function. We use this difference to distinguish conditional compactness from stable compactness and to identify limitations of conditional compactness. A similar analysis distinguishes conditional topology from stable topology. The comparison uses the tools of stable set theory developed in \cite{Guo2026}.

	  In \cite[Remark 5.5]{Guo2024}, we showed that the notion of a conditional set in \cite[Definition 2.1]{Drapeau2016} and the notion of a stable set in \cite{Guo2024} give equivalent descriptions of stability for a nonempty set. This equivalence allows us to reformulate several basic notions from \cite{Drapeau2016} in the language of stable set theory. Working within classical set theory makes it easier to compare the two approaches and to identify the limitations of conditional compactness discussed below.
	  
	   Section \ref{section9.1} reformulates the conditional set operations and compares conditionally injective conditional functions with injective stable functions. We use this distinction to contrast conditionally finite conditional sets with stably finite sets and, in turn, to distinguish conditional compactness from stable compactness. Section \ref{section9.2} examines the relation between conditional topology and stable topology. It also discusses limitations in the theory of conditional compactness developed in \cite{Drapeau2016}, including a gap in the proof of \cite[Proposition 3.25]{Drapeau2016} and its effect on the proofs of \cite[Theorems 3.28, 4.6, and 5.10]{Drapeau2016}. Section \ref{section9.3} concludes with remarks on the scope of stable compactness.
	  
	  \section{The distinction between stably finite sets and conditionally finite conditional sets}\label{section9.1}
	  
	  	The following notation and terminology apply throughout the paper unless stated otherwise.
	  
	  Let $B:=(B,\vee,\wedge,^c,0,1)$ be a complete Boolean algebra \cite{Koppelberg1989}, with join $\vee$, meet $\wedge$, complement $^c$, least element $0$, and greatest element $1$. A nonempty subset $\{ b_i :i\in I\}$ of $B$ is a partition of unity if $\bigvee_{i\in I} b_i =1$ and $b_i \wedge b_j =0$ whenever $i\neq j$. We write $p(1)$ for the family of partitions of unity in $B$. For a nonempty subset $M$ of a complete lattice $L$, we write $\bigvee M$ and $\bigwedge M$ for its supremum and infimum, respectively.
	  
	  We write $\mathbb{N}$ for the set of positive integers and $\mathbb{K}$ for the scalar field $\mathbbR$ of real numbers or $\mathbb{C}$ of complex numbers.
	  
	  Let $\probabilityspace$ be a probability space and let $B_{\mathcal{F}}$ denote
	  its measure algebra. It consists of the equivalence classes of the members of $\mathcal{F}$ and is a complete Boolean algebra \cite{Koppelberg1989}. For each $A\in\mathcal{F}$, we write $a$ for its equivalence class. In any partition of unity $\{ a_i: i\in I\}$ in $B_{\mathcal{F}}$, the set $\{ i\in I: a_i>0\}$ is at most countable. Thus any partition of unity in $B_{\mathcal{F}}$ can be written as $\{ a_n,n\in\mathbb{N}\}$, where each $a_n$ is the equivalence class of $A_n$ for a countable measurable partition $\{ A_n, n\in\mathbb{N}\}$ of $\Omega$.
	  
	  We write $L^0(\mathcal{F},\mathbb{K})$ for the algebra of equivalence classes of $\mathbb{K}$-valued measurable functions on $\probabilityspace$. For $A\in\mathcal{F}$, let $I_A$ be its characteristic function, so that $I_A(\omega)=1$ if $\omega\in A$ and $0$ otherwise. We write $\tilde{I}_A$ or $I_a$ for the equivalence class of $I_A$. We abbreviate $L^0(\mathcal{F},\mathbbR)$ to $L^0(\mathcal{F})$.
	  
	  \begin{definition}[{\cite[Definition 5.3]{Guo2024}}]\label{definition2.1}
	  	\textit{Let} $X$ be a nonempty set and let $\sim$ be an equivalence relation on $X\times B$. For each $(x,a)\in X\times B$, write $x\vert a$ for the equivalence class of $(x,a)$. The relation $\sim$ is called $B$-regular (or regular when $B$ is understood) if it satisfies the following four conditions.
	  	\begin{enumerate}[label=(\arabic*)]
	  		\item $x\vert a= y\vert b$ implies $a=b$.
	  		\item $x\vert a= y\vert a$ implies $x\vert b=y\vert b$ for every $b\leqslant a$. This condition is called consistency.
	  		\item $\{a\in B : x\vert a = y\vert a\}$ has a greatest element for all $x,y\in X$.
	  		\item $x\vert 1=y\vert 1$ implies $x = y$.
	  	\end{enumerate}
	  	Given a $B$-regular equivalence relation $\sim$ on $X\times B$, a nonempty subset $G$ of $X$ is called $B$-stable (or stable when $B$ is understood) with respect to $\sim$ if, for each nonempty subset $\{ x_i :i\in I\}$ of $G$ and each partition of unity $\{ a_i :i\in I\}\in p(1)$, there exists $x\in G$ such that $x\vert a_i=x_i\vert a_i$ for each $i\in I$. Such an $x$ is unique by (2) of Remark \ref{remark2.2}. We denote it by $\sum_{i\in I}x_i\vert a_i$ and call it the concatenation of $\{ x_i :i\in I\}$ along $\{ a_i :i\in I\}$.
	  \end{definition}
	  
	  \begin{remark}\label{remark2.2}
	  	\textit{Let} $\sim$ be a $B$-regular equivalence relation on $X\times B$. The following properties hold.
	  	\begin{enumerate}[label=(\arabic*)]
	  		\item $x\vert 0=y\vert 0$ for all $x,y\in X$. Indeed, let $b$ be the greatest element of $\{ a\in B: x\vert a=y\vert a\}$, which exists by (3) of Definition \ref{definition2.1}. Then $x\vert b=y\vert b$, so $x\vert 0=y\vert 0$ by (2) of Definition \ref{definition2.1}.
	  		\item Let $G$ be a $B$-stable subset of $X$. For each nonempty subset $\{ x_i :i\in I\}$ of $G$ and each $\{ a_i :i\in I\}\in p(1)$, there exists exactly one $x\in G$ such that $x\vert a_i=x_i\vert a_i$ for each $i\in I$. To see uniqueness, suppose that $y\in G$ also satisfies $y\vert a_i=x\vert a_i$ for each $i\in I$. Then the greatest element of $\{ a\in B: x\vert a=y\vert a\}$ is $1$, so $x=y$ by (4) of Definition \ref{definition2.1}.
	  	\end{enumerate}
	  \end{remark}
	  
	  	An $L^0(\mathcal{F},\mathbb{K})$-module $E$ (a left module over the algebra $L^0(\mathcal{F},\mathbb{K})$) is called regular if it has the following property. For any $x,y\in E$, if there is a partition of unity $\{ a_n, n\in \mathbb{N}\}$ in $B_{\mathcal{F}}$ such that $I_{a_n}x=I_{a_n}y$ for each $n\in\mathbb{N}$, then $x=y$. We assume throughout that all $L^0(\mathcal{F},\mathbb{K})$-modules are regular.
	   \begin{example}\label{example2.4}
	  	A nonempty subset $G$ of an $L^0(\mathcal{F},\mathbb{K})$-module $E$ is called $\sigma$-stable (or said to have the countable concatenation property, as in Definition 3.1 of \cite{Guo2010}) if, for every sequence $\{ x_n,n\in\mathbb{N}\}$ in $G$ and every partition of unity $\{ a_n,n\in\mathbb{N}\}$ in $B_{\mathcal{F}}$, there exists $x\in G$ such that $I_{a_n}x=I_{a_n}x_n$ for each $n\in \mathbb{N}$. Regularity of $E$ ensures that $x$ is unique. We call it the countable concatenation of $\{x_n, n \in \mathbb{N}\}$ along $\{a_n, n \in \mathbb{N}\}$ and write it as $\sum_{n\in\mathbb{N}}I_{a_n} x_n$. Define an equivalence relation $\sim$ on $E\times B_{\mathcal{F}}$ by setting $(x,a)\sim(y,b)$ if and only if $a=b$ and $I_a x=I_a y$. Then $\sim$ is $B_{\mathcal{F}}$-regular, and a nonempty subset $G$ of $E$ is $B_{\mathcal{F}}$-stable with respect to $\sim$ if and only if it is $\sigma$-stable. In this case, $\sum_{n\in\mathbb{N}}x_n\vert a_n$ equals $\sum_{n\in\mathbb{N}}I_{a_n} x_n$ for any sequence $\{ x_n,n\in\mathbb{N}\}$ in $G$ and any partition of unity $\{ a_n,n\in\mathbb{N}\}$ in $B_{\mathcal{F}}$. See the proof of \cite[Proposition 5.4]{Guo2024}. Thus $B$-stability generalizes $\sigma$-stability.
	  \end{example}
	 
	 \begin{example}\label{example2.17}
	 	\textit{Let} $X$ be a set with at least two elements, and let $\mathcal{E}(B,X)$ be the family of nonempty subsets $\{ (x_i,a_i):i\in I\}$ of $X\times B$ such that $\{ a_i: i\in I\}\in p(1)$. Two elements $\{ (x_i,a_i):i\in I\}$ and $\{ (y_j,b_j):j\in J\}$ of $\mathcal{E}(B,X)$ are equivalent if $\bigvee\{ a_i:x_i=z\}=\bigvee\{ b_j:y_j=z\}$ for every $z\in X$. Let $s_B(X)=\big\{ [\{ (x_i,a_i):i\in I\}]:\{ (x_i,a_i):i\in I\}\in\mathcal{E}(B,X) \big\}$, where $[\{ (x_i,a_i):i\in I\}]$ denotes the equivalence class of $\{ (x_i,a_i):i\in I\}$. Define $\sim$ on $s_B(X)\times B$ by setting $([\{ (x_i,a_i):i\in I\}],a)\sim ([\{ (y_j,b_j):j\in J\}],b)$ if and only if $a=b$ and $\bigvee\{ a_i \wedge a:x_i=z\}=\bigvee\{ b_j \wedge a:y_j=z\}$ for all $z\in X$. Then $\sim$ is $B$-regular, and $s_B(X)$ is $B$-stable with respect to $\sim$. Each $[(x,1)]$ in $s_B(X)$ can be identified with the corresponding $x\in X$. Under this identification, the concatenation $[\{ (x_i,a_i):i\in I\}]=\sum_{i\in I}[(x_i,1)]\vert a_i$ is written as $\sum_{i\in I}x_i\vert a_i$ and called the step function with value $x_i$ on $a_i$. We call $s_B (X)$ the stabilized set of $X$ with respect to $B$.
	 \end{example}
	 
	 	\begin{definition}[\cite{Guo2026}]\label{definition2.7}
	 	\textit{Let} $X$ be a $B$-stable set. A relation $\mathcalR$ on $X$ is $B$-stable if it is a $B$-stable subset of $X\times X$. This defines $B$-stable preorders, $B$-stable partial orders, and $B$-stable directed relations. We call $(D,\geqslant)$ a $B$-stable directed set if $D$ is a $B$-stable set and $\geqslant$ is a $B$-stable directed relation on $D$.
	 \end{definition}
	 
	 \begin{example}\label{example2.18}
	 	Let $X$ be a partially ordered set or a directed set with relation $\geqslant$. This relation induces a $B$-stable relation $\geqslant$ on $s_B(X)$. Namely, $\sum_{i\in I} x_i\vert a_i\geqslant\sum_{j\in J}y_j\vert b_j$ if and only if $x_i\geqslant y_j$ whenever $a_i\wedge b_j>0$.
	 \end{example}
	 
	 Whenever $X$ is a partially ordered set or a directed set, we equip $s_B(X)$ with the corresponding $B$-stable partial order or direction from Example \ref{example2.18}.
	 
	 \begin{definition}[\cite{Guo2026}]\label{definition2.19}
	 	We call $s_B(\mathbb{N})$ the set of $B$-stable natural numbers. Each $n\in s_B(\mathbb{N})$ can be represented as $n=\sum_{k\in\mathbb{N}}n_k\vert a_k$, with $\{ a_k, k\in\mathbb{N}\}\in p(1)$ and each $n_k\in\mathbb{N}$. The representation is unique when $n_k\neq n_l$ for $k\neq l$. For each $n\in s_B(\mathbb{N})$, the set $\{ l\in s_B(\mathbb{N}):1\leqslant l\leqslant n\}$ is $B$-stable. If $n=\sum_{k=1}^{\infty}n_k \vert a_k$, then $[1,n]:=\{ l\in s_B(\mathbb{N}):1\leqslant l\leqslant n\}$ can be represented as $\sum_{k=1}^{\infty}s(\{ 1,2,\dots,n_k\})\vert a_k$.
	 \end{definition}
	 
	 		\begin{definition}[\cite{Guo2026}]\label{definition2.8}
	 		\textit{Let} $X$ and $Y$ be $B$-stable sets. A function $f: X\to Y$ is $B$-stable if $f(\sum_{i\in I}x_i \vert a_i)=\sum_{i\in I} f(x_i)\vert a_i$ for every $\{ a_i: i\in I\}\in p(1)$ and every nonempty subset $\{ x_i: i\in I\}$ of $X$.
	 	\end{definition}
	 
	 Let $X$ and $Y$ be $B$-stable sets. If $f:X\to Y$ is bijective and $B$-stable, then its inverse $f^{-1}:Y\to X$ is also $B$-stable. A $B$-stable bijection from $X$ to $Y$ is called a $B$-stable isomorphism. The sets $X$ and $Y$ are stably isomorphic if there is a $B$-stable isomorphism from $X$ to $Y$.
	 
	 \begin{definition}[\cite{Guo2026}]\label{definition2.20}
	 	A $B$-stable set $X$ is $B$-stably finite if it is $B$-stably isomorphic to $[1,n]$ for some $n\in s_B(\mathbb{N})$.
	 \end{definition}
	 
	   \begin{definition}[\cite{Guo2026}]\label{definition2.10}
	 	\textit{Let} $X$ be a $B$-stable set.
	 	\begin{enumerate}[label=(\arabic*)]
	 		\item For a nonempty subset $G$ of $X$ and $a\in B$, put $G\vert a=\{ x\vert a: x\in G\}$.
	 		\item For a family $\{ G_i,i\in I\}$ of nonempty subsets of $X$ and a partition $\big\{ a_i :i\in I \}\in p(1)$, call $G:=\{\sum_{i\in I}x_i\vert a_i:x_i\in G_i \text{ for each } i\in I\}$ the concatenation of $\{ G_i,i\in I\big\}$ along $\{ a_i :i\in I \}$. Since $G\vert a_i=G_i\vert a_i$ for each $i\in I$, we write $G$ as $\sum_{i\in I}G_i\vert a_i$. If every $G_i$ is $B$-stable, then so is $G$.
	 		\item For a family $\mathcal{E}$ of nonempty subsets of $X$, its stabilized family is $s(\mathcal{E})=\{\sum_{i\in I}G_i\vert a_i:I \text{ is a nonempty index set, } \{ G_i:i\in I\}\text{ is a nonempty subfamily of }\mathcal{E} \text{ and } \{ a_i :i\in I \}\in p(1)\}$. The family $\mathcal{E}$ is $B$-stable if $s(\mathcal{E})=\mathcal{E}$.
	 		\item A family $\mathcal{E}$ of nonempty subsets of $X$ is $B$-bistable if $\mathcal{E}$ and each of its members are $B$-stable.
	 		\item A family $\{ G_{\gamma} :\gamma\in\varGamma \}$ of nonempty subsets of $X$ is $B$-consistent if $\varGamma$ and each $G_{\gamma}$ are $B$-stable and $G_{\sum_{\beta\in I}\gamma_{\beta}\vert a_{\beta}}=\sum_{\beta\in I} G_{\gamma_{\beta}}\vert a_{\beta}$ for every $\{ a_{\beta} :\beta\in I \}\in p(1)$ and every nonempty subset $\{ \gamma_{\beta}:\beta\in I\}$ of $\varGamma$.
	 	\end{enumerate}
	 \end{definition}

	  \begin{definition}[{\cite[Definition 2.1]{Drapeau2016}}]\label{definition2.5}
	  	A conditional set $\mathcal{X}$ of a nonempty set $X$ and a complete Boolean algebra $B$ is a collection of objects $x\vert a$ for $x\in X$ and $a\in B$ satisfying the following conditions.
	  	\begin{enumerate}[label=(C\arabic*)]
	  		\item If $x|a = y|b$, then $a = b$.
	  		\item If $x,y\in X$ and $a,b\in B$ with $a\leqslant b$, then $x|b = y|b$ implies $x|a = y|a$.
	  		\item If $\{ a_i,i\in I\} \in p(1)$ and $\{ x_i,i\in I\}$ is a nonempty subset of $X$, then there exists a unique element $x\in X$ such that $x|a_i = x_i|a_i$ for all $i$. We call $x$ the concatenation of $\{ x_i,i\in I\}$ along $\{ a_i,i\in I\}$.
	  	\end{enumerate}
	  \end{definition}
	  Let $\mathcal{X} =\{ x|a : x\in X \text{ and } a\in B\}$ be a conditional set. Define an equivalence relation $\sim$ on $X\times B$ by setting $(x,a)\sim (y,b)$ if and only if $x\vert a =y\vert b$. In \cite[Remark 5.5]{Guo2024}, we proved that $\sim$ is $B$-regular and that $X$ is $B$-stable with respect to $\sim$. Conversely, if $X$ is $B$-stable with respect to a $B$-regular equivalence relation $\sim$ on $X\times B$, then $\mathcal{X} =\{x|a : x\in X \text{ and } a\in B\}$ is a conditional set of $X$ and $B$, as also proved in \cite{Guo2024}. Thus $X$ is $B$-stable if and only if $\mathcal{X} =\{ x|a : x\in X \text{ and } a\in B\}$ is a conditional set. We then say that $X$ is the generating set of $\mathcal{X}$, or that $\mathcal{X}$ is generated by $X$.

	  The formulation of stability within classical set theory makes stable sets more accessible. We use stable sets to reformulate several notions from conditional set theory \cite{Drapeau2016} and make the connections between the two theories explicit.
	  
	  For each $a\in B$ with $a>0$, the set $B_a :=\{b: b\in B \text{ and } b\leq a\}$ is a complete Boolean algebra. A $B_a$-stable set is also called an $a$-stable set.
	  
	  \begin{definition}\label{definition9.1}
	  	Let $X$ be a $B$-stable set and let $\mathcal{X}$ be the $B$-conditional set generated by $X$. Write $S(X)$ for the family of $B$-stable subsets of $X$.
	  	\begin{enumerate}
	  		\item [(1)] For any $G\in S(X)$, $\mathcal{G}:=\{x|a:  x\in G \text{ and } a\in B\}$ is called the conditional subset of $\mathcal{X}$ on $1$ generated by $G$. For any $a\in B$, $\mathcal{G}|a:=\{x|b:  x\in G \text{ and } b\in B \text{ with } b\leq a\}$ is called the conditional subset of $\mathcal{X}$ on $a$ generated by the $a$-stable set $G|a:=\{x|a:x\in G\}$.
	  		\item [(2)] $\mathcal{P}(\mathcal{X}):=\bigl\{\mathcal{G}|a:  G\in S(X) \text{ and } a\in B\bigr\}$ is called the conditional power set of $\mathcal{X}$.    
	  	\end{enumerate}
	  \end{definition}
	  
	  For a $B$-stable subset $G$ of a $B$-stable set $X$, we use the corresponding calligraphic letter $\mathcal{G}$ to denote the $B$-conditional subset on $1$ generated by $G$.
	  
	  Let $X$ be a $B$-stable set. By \cite[Proposition 3.4]{Guo2026}, $S(X)$ is a $B$-stable set with respect to the $B$-regular equivalence relation $\sim$ on $S(X)\times B$ defined by $(G,a)\sim (H,b)$ if and only if $a=b$ and $G|a=H|a$. Let $P(\mathcal{X})=\{\mathcal{G}:  G\in S(X)\}$. Define $\sim$ on $P(\mathcal{X})\times B$ by $(\mathcal{G},a)\sim (\mathcal{H},b)$ if and only if $a=b$ and $\mathcal{G}|a=\mathcal{H}|a$. Since $\mathcal{G}|a=\mathcal{H}|a$ if and only if $G|a=H|a$, $\sim$ is a $B$-regular equivalence relation. For any $\{a_i:  i\in I\}\in p(1)$ and any nonempty subset $\{\mathcal{G}_i: i\in I\}$ of $P(\mathcal{X})$, let $G:=\sum_{i\in I} G_i|a_i$ (which exists because $S(X)$ is $B$-stable). The conditional subset $\mathcal{G}$ generated by $G$ satisfies $\mathcal{G}|a_i=\mathcal{G}_i|a_i$ for each $i\in I$. Thus $P(\mathcal{X})$ is $B$-stable with respect to $\sim$, and $\sum_{i\in I} \mathcal{G}_i|a_i$ is generated by $\sum_{i\in I} G_i|a_i$. It follows that $\mathcal{P}(\mathcal{X})$ is the $B$-conditional set generated by $P(\mathcal{X})$.
	  
	  On $\mathcal{P}(\mathcal{X})$, the partial order $\sqsubseteq$ is given by $\mathcal{G}|a \sqsubseteq \mathcal{H}|b$ if and only if $\mathcal{G}|a \subset \mathcal{H}|b$, namely, if $a\leq b$ and $\mathcal{G}|a \subset \mathcal{H}|a$. Moreover, \cite{Drapeau2016} proves that $\mathcal{P}(\mathcal{X})$ is a complete Boolean algebra with the greatest element $\mathcal{X}:=\mathcal{X}| 1$ and the smallest element $\mathcal{X}| 0$ (called the conditional empty set). We introduce the corresponding operations on stable sets for use in Section \ref{section9.2}.
	  
	  \begin{definition}\label{definition9.2}
	  	Let $X$ be a $B$-stable set, let $\{a_i:  i\in I\}$ be a nonempty subset of $B$, and let $\{G_i:  i\in I\}$ be a family of $B$-stable subsets of $X$.
	  	\begin{enumerate}
	  		\item [(1)] Let $G=\bigcup\Bigl\{ \sum_{i\in I} G_i|a'_i + X|\left( \bigvee_{i\in I}a_i\right) ^c :  \{a_i':  i\in I\}\in p\left( \bigvee_{i\in I}a_i\right) \text{ such that }a_i'\leq a_i \text{ for each }i\in I\Bigr\} $. Then $G| \bigvee_{i\in I}a_i$ is called the stable union of $\{G_i|a_i:  i\in I\}$, denoted by $\bigsqcup_{i\in I} G_i|a_i$.
	  		\item [(2)] Let $c=\bigvee\{b\in B:  b\leq \bigwedge_{i\in I}a_i \text{ and } \bigcap_{i\in I}(G_i| b)\neq \emptyset\}$ and $G=\{x\in X:  x| c\in \bigcap_{i\in I}(G_i| c)\}$. Then $G| c$ is called the stable intersection of $\{G_i|a_i:  i\in I\}$, denoted by $\bigsqcap_{i\in I} G_i|a_i$.
	  		\item [(3)] For any $G\in S(X)$ and $a\in B$, let $(G|a)^\sqsubset=\bigsqcup\bigl\{H| c:  H\in S(X),\ c\in B,\text{ are such that } (H| c)\sqcap(G|a)=X|0\bigr\}$. Then $(G|a)^\sqsubset$ is called the stable complement of $G|a$.
	  	\end{enumerate}	
	  \end{definition}

	  \begin{remark}\label{remark9.3}
	  	(1) By \cite[Lemma 3.1]{Guo2026}, the family $\mathcal{E}:=\Bigl\{\sum_{i\in I} G_i|a_i' + X| \bigl(\bigvee_{i\in I}a_i\bigr)^c: \{a_i':  i\in I\}\in p\bigl(\bigvee_{i\in I}a_i\bigr) \text{ such that }\ a_i'\leq a_i \text{ for each }i\in I\Bigr\}$ in Definition \ref{definition9.2}(1) is nonempty. It consists of $B$-stable subsets of $X$ and is itself a $B$-stable family. Thus $\bigcup \mathcal{E}$ is a $B$-stable set.
	  	
	  	(2) The supremum $c$ in Definition \ref{definition9.2}(2) is attained, so $\bigcap_{i\in I}(G_i\lvert c)\neq \emptyset$. The resulting set $G$ is $B$-stable.
	  	
	  	(3) In Definition \ref{definition9.2}(3), write $W\lvert d=(G\lvert a)^\sqsubset$. Then $W\lvert d$ is the unique $d$-stable subset of $X\lvert d$ such that $(W\lvert d)\sqcup(G\lvert a)=X\lvert 1$ and $(W\lvert d)\sqcap(G\lvert a)=X\lvert 0$.
	  	
	  	(4) By the constructions in the proof of \cite[Theorem 2.9]{Drapeau2016}, the conditional subset generated by $\bigsqcup_{i\in I}G_i\lvert a_i$ is $\bigsqcup_{i\in I}\mathcal{G}_i\lvert a_i$, the conditional union of $\{\mathcal{G}_i\lvert a_i\colon i\in I\}$. The conditional subset generated by $\bigsqcap_{i\in I}G_i\lvert a_i$ is the conditional intersection $\bigsqcap_{i\in I}\mathcal{G}_i\lvert a_i$ of $\{\mathcal{G}_i\lvert a_i\colon i\in I\}$. The conditional subset generated by $(G\lvert a)^\sqsubset$ is the conditional complement $(\mathcal{G}\lvert a)^\sqsubset$ of $\mathcal{G}\lvert a$.
	  	
	  	(5) By \cite[Theorem 2.9]{Drapeau2016}, $(\mathcal{P}(\mathcal{X}),\sqcup,\sqcap,^\sqsubset)$ is a complete Boolean algebra. The conditional complement of a conditional subset of $\mathcal{X}$ on $1$ need not be a conditional subset on $1$. This restricts the use of conditional complements in the study of conditional compactness. See Remark \ref{remark9.18} for details.
	  \end{remark}
	  
	  A conditional set, such as the $B$-conditional set $\mathcal{X}:=\{x\lvert a\colon x\in X \text{ and } a\in B\}$, consists of restrictions of elements of the generating $B$-stable set $X$. The definition of a conditional function in \cite{Drapeau2016} uses a stable function between the generating sets.
	  
	  \begin{definition}[{\cite[p.569]{Drapeau2016}}]\label{definition9.4}
	  	Let $\mathcal{X}$ and $\mathcal{Y}$ be $B$-conditional sets generated by $B$-stable sets $X$ and $Y$, respectively. A conditional function $\textbf{f}$ from $\mathcal{X}$ to $\mathcal{Y}$ is the conditional set generated by the graph $\{(x,f(x))\colon x\in X\}$ of a $B$-stable function $f$ from $X$ to $Y$. We call $\textbf{f}$ conditionally injective if, whenever $x_1$ and $x_2$ in $X$ satisfy $x_1 |a \neq x_2 |a$ for every $a\in B$ with $a>0$, their images satisfy $f(x_1)|a\neq f(x_2)|a$ for every $a\in B$ with $a>0$. We call $\textbf{f}$ conditionally surjective if $f$ is surjective.
	  \end{definition}
	  
	  \begin{remark}\label{remark9.5}
	  	Let $\mathcal{X}$, $\mathcal{Y}$, $X$, and $Y$ be as in Definition \ref{definition9.4}. We call $\textbf{f}:\mathcal{X}\to\mathcal{Y}$ in Definition \ref{definition9.4} the conditional function induced by the $B$-stable function $f:X\to Y$. For elements $x_1$ and $x_2$ in $X$, let $\textbf{x}_1=\{x_1|a:a\in B\}$ and $\textbf{x}_2=\{x_2|a:a\in B\}$ be the conditional sets generated by the singletons $\{x_1\}$ and $\{x_2\}$, respectively. Such sets are called conditional elements in \cite{Drapeau2016}. Similarly, write $\textbf{f}(\textbf{x}_1)=\{f(x_1)|a:a\in B\}$ and $\textbf{f}(\textbf{x}_2)=\{f(x_2)|a:a\in B\}$. By Definition \ref{definition9.4}, $\textbf{f}$ is conditionally injective if and only if $\textbf{x}_1\sqcap\textbf{x}_2=\mathcal{X}|0$ implies $\textbf{f}(x_1)\sqcap\textbf{f}(x_2)=\mathcal{Y}|0$. If $X$ is a $B$-stable set that is not fully hereditarily different, there are no distinct elements $e$ and $g$ in $X$ such that $e|a\neq g|a$ for every $a\in B$ with $a>0$ (equivalently, $e\sqcap g=\mathcal{X}|0$). In this case, the contrapositive of the condition in Definition \ref{definition9.4} says that $\textbf{f}(\textbf{x}_1)\sqcap\textbf{f}(\textbf{x}_2)\neq\mathcal{Y}|0$ implies $\textbf{x}_1\sqcap\textbf{x}_2\neq\mathcal{X}|0$. Equivalently, if there is an $a\in B$ with $a>0$ such that $f(x_1)|a =f(x_2)| a$, then there is a $b\in B$ with $b>0$ such that $x_1 |b =x_2 |b$. We use this formulation in Definition \ref{definition9.6}.
	  \end{remark}

	\begin{definition}\label{definition9.6}
		Let $\mathcal{X}$, $\mathcal{Y}$, $X$, and $Y$ be as in Definition \ref{definition9.4}, and let $\textbf{f}:\mathcal{X}\to\mathcal{Y}$ be the conditional function induced by a $B$-stable function $f:X\to Y$. We call $\textbf{f}$ conditionally surjective if $f$ is surjective. We call $\textbf{f}$ conditionally injective if, whenever $x_1$ and $x_2$ in $X$ and $a\in B$ with $a>0$ satisfy $f(x_1)|a=f(x_2)|a$, there exists $b\in B$ with $b>0$ such that $x_1|b=x_2|b$.
	\end{definition}
	
	Proposition \ref{proposition9.7} and Example \ref{example9.8} clarify the relation between conditional injectivity and injectivity of the inducing function. We first recall a criterion for injectivity from \cite{Guo2026}.
	
	\begin{proposition}[{\cite[Lemma 3.11]{Guo2026}}]\label{proposition2.18}
		Let $X$ and $Y$ be $B$-stable sets, and let $f: X\to Y$ be a $B$-stable function. Then $f$ is injective if and only if $f(x_1)\vert a \neq f(x_2)\vert a$ for any $x_1$ and $x_2$ in $X$ and $a\in B$ with $a>0$ such that $x_1 \vert a\neq x_2 \vert a$.
	\end{proposition}
	
	\begin{proposition}\label{proposition9.7}
			Let $\mathcal{X}$, $\mathcal{Y}$, $X$, and $Y$ be as in Definition \ref{definition9.4}, and let $\textbf{f}:\mathcal{X}\to\mathcal{Y}$ be the conditional function induced by a $B$-stable function $f:X\to Y$. Then the following assertions hold.
			\begin{enumerate}
			\item[(1).] $\textbf{f}$ is conditionally injective if $f$ is injective.
			\item[(2).] When $X$ is fully hereditarily different, so that there exist distinct elements $x_1$ and $x_2$ in $X$ such that $x_1|a\neq x_2|a$ for every $a\in B$ with $a>0$, $\textbf{f}$ is conditionally injective if and only if $f$ is injective.
		\end{enumerate}
	\end{proposition}
	
	\begin{proof}
		(1) Suppose that $f$ is injective. Take $e$ and $g$ in $X$ and $a\in B$ with $a>0$ such that $f(e)|a=f(g)|a$. If $e|b\neq g|b$ for every $b\in B$ with $b>0$, then $f(e)|b\neq f(g)|b$ for every $b\in B$ with $b>0$ by Proposition \ref{proposition2.18}, which contradicts $f(e)|a=f(g)|a$.
		
		(2) By (1), it remains to show that conditional injectivity implies injectivity. Take $e$ and $g$ in $X$ and $a\in B$ with $a>0$ such that $e|a\neq g|a$. We show that $f(e)|a\neq f(g)|a$. Since $e|a\neq g|a$, we have $a\wedge H(e,g)>0$, where $H(e,g)$ is the hereditarily different degree between $e$ and $g$ (see \cite[Definition 3.7]{Guo2026}). Set $\hat{e}=e|H(e,g)+x_1|H(e,g)^c$ and $\hat{g}=g|H(e,g)+x_2|H(e,g)^c$. Then $\hat{e}|c\neq \hat{g}|c$ for every $c\in B$ with $c>0$. Since $\textbf{f}$ is conditionally injective, $f(\hat{e})|c\neq f(\hat{g})|c$ for every $c\in B$ with $c>0$. By the $B$-stability of $f$, $f(e)|a\wedge H(e,g) = f(\hat{e})|a\wedge H(e,g)$ and $f(g)|a\wedge H(e,g) = f(\hat{g})|a\wedge H(e,g)$. Hence $f(e)|a\wedge H(e,g)\neq f(g)|a\wedge H(e,g)$, which implies $f(e)|a\neq f(g)|a$.
	\end{proof}

 Let $L^0(\mathcal{F},\mathbb{N})$ be the set of equivalence classes of positive integer-valued random variables on $\probabilityspace$. This set is a $\sigma$-stable subset of $L^0(\mathcal{F})$. Let $\bar{L}^0(\mathcal{F})$ be the set of equivalence classes of extended real-valued random variables on $\probabilityspace$. The usual partial order $\leqslant$ on $\bar{L}^0(\mathcal{F})$ is defined by $\xi\leqslant\eta$ if and only if $\xi^0(\omega)\leqslant\eta^0(\omega)$ for almost all $\omega$ in $\Omega$, where $\xi^0$ and $\eta^0$ are representatives of $\xi$ and $\eta$ in $\bar{L}^0(\mathcal{F})$. By \cite{Dunford1958}, $(\bar{L}^0(\mathcal{F}),\leqslant)$ is a complete lattice, and $L^0(\mathcal{F})$, as a sublattice of $\bar{L}^0(\mathcal{F})$, is Dedekind-complete. We also write $L^0_{+}(\mathcal{F})=\{\xi\in L^0(\mathcal{F},\mathbb{R})|\xi\geq 0\}$.

The inducing function in Example \ref{example9.8} fails to be injective even though the conditional function is conditionally injective.

\begin{example}\label{example9.8}
Let $(\Omega,\mathcal{F},P)$ be an atomless probability space. Take $A\in\mathcal{F}$ with $0<P(A)<1$ and set $X=I_a L^0(\mathcal{F},\mathbb{N})$, where $a$ is the equivalence class of $A$. Let $Y=L^0(\mathcal{F},\mathbb{N})$, so $Y=s_{B_\mathcal{F}}(\mathbb{N})$. Both $X$ and $Y$ are $\sigma$-stable. Define $f:X\to Y$ by $f(x)=1$ for every $x\in X$. The conditional function $\textbf{f}:\mathcal{X}\to\{ 1|b:b\in B_{\mathcal{F}}\}$ induced by the $\sigma$-stable function $f:X\to\{ 1\}$ is a conditional bijection by Definition \ref{definition9.6}. The inducing function $f:X\to\{ 1\}$ is $\sigma$-stable and surjective and fails to be injective. Moreover, $X$ is conditionally finite in the sense of \cite[Definition 2.23]{Drapeau2016}. Proposition \ref{proposition9.9} shows that $X$ is not stably finite.
\end{example}
		
		\begin{proposition}\label{proposition9.9}
			Let $X$ be as in Example \ref{example9.8}. Then $X$ is not stably finite.
		\end{proposition}
		
		\begin{proof}
		If $X=I_{a}L^0(\mathcal F,\mathbb N)$ is $B_{\mathcal F}$-stably finite, then there exist $n\in L^0(\mathcal F,\mathbb N)$ and a $B_{\mathcal F}$-stable bijection $g:[1,n]\to X$. Let
		$$\eta=\sum_{k=1}^{\infty} I_{(n=k)}\xi_k,$$
		where $\xi_k=\bigvee_{l=1}^{k} g(l\wedge n)$ for each $k\in\mathbb N$. Then $\eta\in L_{+}^0(\mathcal F)$.
		
		Fix $m\in[1,n]$. For each $k\in\mathbb N$ and $1\leqslant l\leqslant k$,
		$$I_{(m=l)\wedge (n=k)}m=I_{(m=l)\wedge (n=k)}(l\wedge n).$$
		Then
		$$m=I_{(m=l)\wedge (n=k)}(l\wedge n)+I_{(m=l)^{c}\vee (n=k)^{c}}m.$$
		By the $B_{\mathcal F}$-stability of $g$, we have
		\begin{align*}
			I_{(m=l)\wedge (n=k)}g(m)&=I_{(m=l)\wedge (n=k)}(I_{(m=l)\wedge (n=k)}g(l\wedge n)+I_{(m=l)^{c}\vee (n=k)^{c}}g(m))\\
			&=I_{(m=l)\wedge (n=k)}g(l\wedge n)\\
			&\leqslant I_{(m=l)\wedge (n=k)}\xi_k\\
			&=I_{(m=l)\wedge (n=k)}\eta
		\end{align*}
		for each $k\in\mathbb N$ and $1\leqslant l\leqslant k$.
		Since $\{(m=l)\wedge (n=k):k\in\mathbb N, 1\leqslant l\leqslant k\}\in p(1)$, $g(m)\leqslant\eta$ for every $m\in[1,n]$, which, combined with the surjectivity of $g$, implies that $X$ is a.s. bounded, a contradiction.

		\end{proof}
		
		\begin{remark}
			Example \ref{example9.8} and Proposition \ref{proposition9.9} distinguish stable finiteness from conditional finiteness. In particular, the generating set of a conditionally finite conditional set in the sense of \cite{Drapeau2016} need not be stably finite. The theory of conditional compactness developed in \cite{Drapeau2016} is distinct from the theory of stable compactness and has a corresponding limitation.
		\end{remark}
		
			\begin{remark}\label{remark9.6}
			The stable axiom of choice \cite[Theorem 2.11]{Guo2026} is a basic result in stable set theory and requires a nontrivial proof. The theorem in \cite[Theorem 2.11]{Guo2026} applies only to consistent families. Let $X$ be a $B$-stable set and let $\mathcal{E}$ be a $B$-bistable family of $B$-stable subsets of $X$. Set $\hat{\mathcal{E}}=\{ \mathcal{G} \lvert a :G\in\mathcal{E} \text{ and } a\in B\}$. In \cite{Drapeau2016}, families such as $\hat{\mathcal{E}}$ are treated implicitly as conditional families (or collections) of conditional subsets of $\mathcal{X}$ on $1$. The authors formulate a conditional axiom of choice for such families in \cite[Theorem 2.26]{Drapeau2016}. We call $\hat{\mathcal{E}}$ a consistent conditional family if $\mathcal{E}$ is consistent. The authors of \cite{Drapeau2016} did not introduce this consistency condition, and their proof does not establish that the choice function is stable.
		\end{remark}

		
		\section{Limitations of conditional compactness}\label{section9.2}
		We recall two definitions from \cite{Guo2026}.
		
			\begin{definition}[\cite{Guo2026}]\label{definition2.25}
			A topological space $(X,\mathcal{T})$ is $B$-stable if $X$ is a $B$-stable set and $\mathcal{T}$ has a $B$-bistable base.
		\end{definition}

		\begin{definition}[\cite{Guo2026}]\label{definition2.32}
			A $B$-stable topological space $(X,\mathcal{T})$ is $B$-stably compact if every $B$-bistable open cover of $X$ has a $B$-stably finite subcover. A $B$-stable subset $Y$ of $X$ is $B$-stably compact if $(Y,\mathcal{T}_{Y})$ is $B$-stably compact.
			
		\end{definition}
		
		Throughout this section, $S(X)$ denotes the family of $B$-stable subsets of a $B$-stable set $X$. If $(X,\mathcal{T})$ is a $B$-stable topological space, $S(\mathcal{T})$ denotes the family of its $B$-stable open subsets.
		
		Let $X$ be a $B$-stable set and let $\mathcal{X}$ be the $B$-conditional set it generates. The set $\mathcal{P}\left( \mathcal{P}(\mathcal{X})\right)$ is itself a $B$-conditional set, generated by the $B$-stable set $P\left( \mathcal{P}(\mathcal{X})\right)$. Following \cite{Drapeau2016}, we call its elements $B$-conditional collections.
		
		\begin{definition}\label{definition9.8}
			Let $X$ be a $B$-stable set. A $B$-conditional collection of $B$-conditional subsets of $\mathcal{X}$ is an element $\hat{\mathcal{T}}$ of $\mathcal{P}(\mathcal{P}(\mathcal{X}))$. By definition, there exist $b\in B$ and a $B$-stable family $\mathcal{E}$ of $B$-stable subsets of $X$ such that $\hat{\mathcal{T}}=\{\mathcal{G}|a: G\in \mathcal{E}\text{ and }a\leq b\}$. In particular, when $b=1$ and $\hat{\mathcal{T}}\in P(\mathcal{P}(\mathcal{X}))$, $\hat{\mathcal{T}}$ and $\mathcal{E}$ determine each other uniquely. We call $\mathcal{E}$ the generating family of $\hat{\mathcal{T}}$ and denote it by $\mathcal{E}_{\hat{\mathcal{T}}}$.
		\end{definition}
		
		Definition \ref{definition9.9} is an equivalent formulation of~\cite[Definition 3.1]{Drapeau2016}.
		
		\begin{definition}\label{definition9.9}
			Let $X$ be a $B$-stable set. A $B$-conditional collection $\hat{\mathcal{T}}$ of $B$-conditional subsets of $\mathcal{X}$ is a $B$-conditional topology on $\mathcal{X}$ if it satisfies the following three conditions.
			\begin{enumerate}
				\item [(1)] $\mathcal{X}\in \hat{\mathcal{T}}$;
				\item [(2)] $\mathcal{O}_1\sqcap \mathcal{O}_2\in \hat{\mathcal{T}}$ for any $\mathcal{O}_1,\mathcal{O}_2\in \hat{\mathcal{T}}$;
				\item [(3)] $\sqcup_{i\in I}\mathcal{O}_i\in \hat{\mathcal{T}}$ for any nonempty subfamily $\{\mathcal{O}_i:  i\in I\}$ of $\hat{\mathcal{T}}$.
			\end{enumerate}
			$(\mathcal{X},\hat{\mathcal{T}})$ is called a $B$-conditional topological space.
			An element of $\hat{\mathcal{T}}$ is a $B$-conditionally open conditional subset of $\mathcal{X}$. A $B$-conditional subset $\mathcal{F}$ of $\mathcal{X}$ is $B$-conditionally closed if $\mathcal{F}^\sqsubset\in \hat{\mathcal{T}}$.
		\end{definition}
		
			Conditional closures, interiors, and neighborhoods were also defined in \cite{Drapeau2016}.
			
		\begin{definition}[\cite{Drapeau2016}]
			A conditional topological space $(\mathcal{X},\hat{\mathcal{T}})$ is conditionally compact if every conditional open cover of $\mathcal{X}$ has a conditionally finite subcover. It is conditionally Hausdorff if, for every pair $\textbf{x},\textbf{y}$ of conditional elements of $\mathcal{X}$ with $\textbf{x}\sqcap \textbf{y}=\mathcal{X}|0$, there exist a conditional neighborhood $\textbf{U}$ of $\textbf{x}$ and a conditional neighborhood $\textbf{V}$ of $\textbf{y}$ such that $\textbf{U}\sqcap \textbf{V}=\mathcal{X}|0$.
		\end{definition}

	By Definition \ref{definition9.9}, $\mathcal{X}\lvert 0$ belongs to $\hat{\mathcal{T}}$. Since $\mathcal{X}\in \hat{\mathcal{T}}$, the collection $\hat{\mathcal{T}}$ lies in $P(\mathcal{P}(\mathcal{X}))$ and has a unique generating family $\mathcal{E}_{\hat{\mathcal{T}}}$. The following characterization of a conditional topology in terms of its generating family will let us relate conditional and stable topologies.
	
	\begin{theorem}\label{theorem9.10} 
		Let $X$ be a $B$-stable set. Then an element $\hat{\mathcal{T}}$ of $P(\mathcal{P}(\mathcal{X}))$ is a $B$-conditional topology on $\mathcal{X}$ if and only if $\mathcal{E}_{\hat{\mathcal{T}}}$ satisfies the following three conditions.
		\begin{enumerate}
			\item [(1)] $X\in \mathcal{E}_{\hat{\mathcal{T}}}$;
			\item [(2)] $G_1\cap G_2$ is either empty or belongs to $\mathcal{E}_{\hat{\mathcal{T}}}$ for any $G_1,G_2$ in $\mathcal{E}_{\hat{\mathcal{T}}}$;
			\item [(3)] $\bigcup\mathcal{E}_{1}\in \mathcal{E}_{\hat{\mathcal{T}}}$ for any nonempty $B$-stable subfamily $\mathcal{E}_{1}$ of $\mathcal{E}_{\hat{\mathcal{T}}}$.
		\end{enumerate}
	\end{theorem}
	\begin{proof}
		Write $\hat{\mathcal{T}}=\{\mathcal{G}|a:G\in \mathcal{E}_{\hat{\mathcal{T}}} \text{ and } a\in B\}$ and set $\hat{\mathcal{T}}_{0}=\{G|a:  G\in \mathcal{E}_{\hat{\mathcal{T}}} \text{ and }a\in B\}$. Thus $\hat{\mathcal{T}}_0$ is the family of generating sets of the elements of $\hat{\mathcal{T}}$.
		
		\textbf{Necessity}. Condition (1) follows from $\mathcal{X}\in\hat{\mathcal{T}}$. For (2), if $G_1\cap G_2$ is nonempty, it is the generating set of $G_1 \sqcap G_2$ and hence belongs to $\mathcal{E}_{\hat{\mathcal{T}}}$. For (3), we have $\bigsqcup\{\mathcal{G}:G\in \mathcal{E}_{1}\}\in \hat{\mathcal{T}}$. The identity $\bigcup\mathcal{E}_{1}=\bigsqcup\mathcal{E}_{1}$ follows from the proof of \cite[Lemma 3.5]{Guo2026}. Thus $\bigcup\mathcal{E}_{1}$ is the generating set of $\bigsqcup\{\mathcal{G}:G\in \mathcal{E}_{1}\}$ and belongs to $\mathcal{E}_{\hat{\mathcal{T}}}$.
		
		\textbf{Sufficiency}. By (1), $\mathcal{X}\in \hat{\mathcal{T}}$. Let $G_1$ and $G_2$ be in $\mathcal{E}_{\hat{\mathcal{T}}}$ and let $a_{1}$ and $a_{2}$ be in $B$. To prove $\mathcal{G}_{1}|a_{1}\sqcap \mathcal{G}_{2}|a_{2}\in \hat{\mathcal{T}}$, it suffices to show that $G_1|a_1\sqcap G_2|a_2\in \hat{\mathcal{T}}_{0}$. If $G_1|a_1\sqcap G_2|a_2=X|0$, then we are done. Otherwise, let $G_1|a_1\sqcap G_2|a_2=G|c$ with $c\in B$, $c>0$, and $G\in S(X)$. By the definition of the stable intersection, $G|c=(G_1|c)\cap (G_2|c)=\bigl[(G_1|c+X|c^c)\cap (G_2|c+X| c^c)\bigr]|c\in \hat{\mathcal{T}}_{0}$ since $G_1|c+X|c^c$ and $G_2|c+X|c^c$ both belong to $\mathcal{E}_{\hat{\mathcal{T}}}$. 

For the union condition, let $\{\mathcal{G}_i|a_i:i\in I\}$ be a nonempty subfamily of $\hat{\mathcal{T}}$. To show that $\bigsqcup_{i\in I} \mathcal{G}_i|a_i\in \hat{\mathcal{T}}$, it suffices to show that $\bigsqcup_{i\in I} G_i|a_i\in \hat{\mathcal{T}}_0$. By the definition of the stable union, $\bigsqcup_{i\in I} G_i|a_i = G|\bigvee_{i\in I}a_i$, where $G=\bigcup\mathcal{E}_1$, and $\mathcal{E}_1=\Bigl\{\sum_{i\in I} G_i|b_i + X|(\bigvee_{i\in I}a_i)^c:\{b_i:  i\in I\}\in p(\bigvee_{i\in I}a_i) \text{ such that } b_i\leq a_i \text{ for each }i\in I\Bigr\}$. By (3), $G\in \mathcal{E}_{\hat{\mathcal{T}}}$, so $G|\bigvee_{i\in I}a_i\in \hat{\mathcal{T}}_0$.
	\end{proof}		
	
	Let $(X,\mathcal{T})$ be a $B$-stable topological space. Theorem \ref{theorem9.11} characterizes $S(\mathcal{T})$. By Theorem \ref{theorem9.10}, this family gives the link between $\mathcal{T}$ and a conditional topology on $\mathcal{X}$.
	
	\begin{theorem}\label{theorem9.11}
		Let $X$ be a $B$-stable set and let $\mathcal{E}$ be a $B$-stable subfamily of $S(X)$. Then $\mathcal{E}$ is the family of nonempty $B$-stable open subsets of $X$ for some $B$-stable topology $\mathcal{T}$ on $X$ (that is, $\mathcal{E}=S(\mathcal{T})$) if and only if $\mathcal{E}$ satisfies the following three conditions.
		\begin{enumerate}
			\item [(1)] $X\in \mathcal{E}$;
			\item [(2)] $G_1\cap G_2$ is either empty or belongs to $\mathcal{E}$ for any $G_1$ and $G_2$ in $\mathcal{E}$;
			\item [(3)] $\bigcup\mathcal{E}_{1}\in \mathcal{E}$ for any nonempty $B$-stable subfamily $\mathcal{E}_{1}$ of $\mathcal{E}$.
		\end{enumerate}
	\end{theorem}
	\begin{proof}
		\textbf{Necessity}. If $\mathcal{T}$ is a $B$-stable topology on $X$ and $\mathcal{E}=S(\mathcal{T})$, conditions (1) and (2) follow from the topology axioms. For (3), $\bigcup\mathcal{E}_{1}$ is open and is $B$-stable by \cite[Lemma 3.5]{Guo2026}. Hence $\bigcup\mathcal{E}_{1}\in \mathcal{E}$.
		
		\textbf{Sufficiency}. Conditions (1) and (2) show that $\mathcal{E}$ is a base for a $B$-stable topology $\mathcal{T}$ on $X$, so $\mathcal{E}\subset S(\mathcal{T})$. Conversely, if $G\in S(\mathcal{T})$, there is a nonempty subfamily $\mathcal{E}_2$ of $\mathcal{E}$ such that $G=\bigcup\mathcal{E}_2$. Let $\mathcal{E}_1=s(\mathcal{E}_2)$ be the $B$-stabilized family of $\mathcal{E}_2$. Since $G$ is $B$-stable and contains every member of $\mathcal{E}_2$, it also contains every member of $\mathcal{E}_1$. By (3), $G=\bigcup s(\mathcal{E}_2)=\bigcup\mathcal{E}_1\in \mathcal{E}$. Thus $\mathcal{E}=S(\mathcal{T})$.
	\end{proof}
	
	\begin{corollary}\label{corollary9.12}
		Let $(X,\mathcal{T})$ be a $B$-stable topological space and set $\hat{\mathcal{T}}=\{\mathcal{G}|a:G\in S(\mathcal{T}) \text{ and } a\in B\}$. Then $(\mathcal{X},\hat{\mathcal{T}})$ is a $B$-conditional topological space. Conversely, let $(\mathcal{X},\hat{\mathcal{T}})$ be a $B$-conditional topological space. Then $(X,\mathcal{T})$ is a $B$-stable topological space, where $\mathcal{T}$ is the topology on $X$ whose $B$-stable open subsets form the family $\mathcal{E}_{\hat{\mathcal{T}}}$.
	\end{corollary}	
	
	Proposition \ref{lemma9.15} relates stable closed sets to conditional closed sets on $1$.
	
	\begin{proposition}\label{lemma9.15}
		Let $(X,\mathcal{T})$ be a $B$-stable topological space and $(\mathcal{X},\hat{\mathcal{T}})$ correspond to $(X,\mathcal{T})$ as in Corollary \ref{corollary9.12}. Then, for any $B$-stable subset $Y$ of $X$, $cl(Y)$ is the generating set of $\overline{\mathcal{Y}}$, where $\overline{\mathcal{Y}}$ denotes the conditional closure of $\mathcal{Y}$. Thus $Y$ is $\mathcal{T}$-closed if and only if $\mathcal{Y}$ is $\hat{\mathcal{T}}$-conditionally closed.
	\end{proposition}
	\begin{proof}
		Fix $x\in X$ and let $\mathcal{B}_x=\{V_x:V_x\text{ is a }B\text{-stable open neighborhood of }x\}$. Since $\mathcal{T}$ is stable, $\mathcal{B}_x$ is a $B$-stable family and a neighborhood base at $x$. Let $\textbf{x}=\{x|a:a\in B\}$ be the $B$-conditional set generated by the $B$-stable set $\{x\}$. Then $\hat{\mathcal{B}}_x:=\{\mathcal{V}_x:V_x\in \mathcal{B}_x\}$ is a conditional neighborhood base at $\textbf{x}$. Now $x\in cl(Y)$ if and only if $Y\cap V_x\neq \emptyset$ for every $V_x\in \mathcal{B}_x$. The latter condition holds if and only if $\mathcal{Y}\sqcap \mathcal{V}_x$ is on $1$ for every $V_x\in \mathcal{B}_x$. By \cite[Proposition 3.7]{Drapeau2016}, $cl(Y)$ is therefore the generating set of $\overline{\mathcal{Y}}$.
	\end{proof}
	
	Proposition \ref{lemma9.16} translates between stable and conditional set operations. Its assertions follow from the definitions.
	
	\begin{proposition}\label{lemma9.16}
		Let $X$ be a $B$-stable set. Then the following hold.
		\begin{enumerate}	
			\item [(1)] For a $B$-stable family $\mathcal{E}$ of $B$-stable subsets of $X$, $\bigcup\mathcal{E}=\bigsqcup\mathcal{E}$, that is, $\bigcup\mathcal{E}$ is exactly the generating set of $\bigsqcup\{\mathcal{G}:G\in \mathcal{E}\}$.
			\item [(2)] For any nonempty family $\mathcal{E}$ of $B$-stable subsets of $X$ such that $\bigsqcap\{\mathcal{G}:G\in \mathcal{E}\}$ is on $1$, $\bigcap\mathcal{E}$ is exactly the generating set of $\bigsqcap\{\mathcal{G}:G\in \mathcal{E}\}$.
		\end{enumerate}
	\end{proposition}
	
 Proposition \ref{corollary9.17}, which is \cite[Proposition 3.25]{Drapeau2016}, gives the main characterizations of conditional compactness. Remark \ref{remark9.18} identifies a gap in its proof and explains how it affects subsequent results on conditional compactness.
	
	\begin{proposition}\label{corollary9.17}
		Let $(\mathcal{X},\hat{\mathcal{T}})$ be a $B$-conditional topological space. Then the following are equivalent:
		\begin{enumerate}
			\item [(i)] $\mathcal{X}$ is conditionally compact.
			
			\item [(ii)] Every conditional filter on $\mathcal{X}$ has a conditional cluster point.
			
			\item [(iii)] Every conditional ultrafilter on $\mathcal{X}$ has a conditional limit point.
			
			\item [(iv)] For every conditional family $\{\mathcal{F}_i:  i\in I\}$ of conditionally closed subsets of $\mathcal{X}$ with the conditionally finite intersection property, $\bigsqcap_{i\in I}\mathcal{F}_i$ is on $1$.
		\end{enumerate}
	\end{proposition}

		To compare these characterizations with those of stable compactness, we recall the following result from \cite{Guo2026}.
		\begin{proposition}[{\cite[Theorem 2.32]{Guo2026}}]\label{proposition3.12}
			\textit{Let} $(X,\mathcal{T})$ be a $B$-stable topological space. Then the following statements are equivalent.
			\begin{enumerate}[label=(\arabic*)]
				\item $(X,\mathcal{T})$ is $B$-stably compact;
				\item Every $B$-stable family of $B$-stable closed subsets of $X$ has a nonempty intersection whenever the family has the finite intersection property;
				\item Every $B$-stable net in $X$ admits a convergent $B$-stable subnet;
				\item Every $B$-stable filter on $X$ admits a cluster point.
			\end{enumerate}
		\end{proposition}
	
	\begin{remark}\label{remark9.18}
	Conditions (i) and (iv) in Proposition \ref{corollary9.17} both use the notion of a conditionally finite conditional set. They differ from (1) and (2), respectively, in Proposition \ref{proposition3.12}. Conditions (ii) and (iii) in Proposition \ref{corollary9.17} are equivalent and correspond to (4) in Proposition \ref{proposition3.12}. In light of this comparison, we question the equivalence asserted in Proposition \ref{corollary9.17}.
	
	In the second paragraph of the proof of \cite[Proposition 3.25]{Drapeau2016}, the authors seek to prove that (i) implies (iv). They argue by contradiction and set $\mathcal{O}_i:=\mathcal{F}_i^\sqsubset$ for each $i\in I$. When every $\mathcal{O}_i$ is on $1$, their argument goes through. For a conditionally open subset $\mathcal{O}_i$ on $a_i$ with $a_i<1$, they replace $\mathcal{O}_i$ by $\hat{\mathcal{O}}_i=\mathcal{O}_i|a_i + \mathcal{X}|a_i^c$. In this case the replacement does not yield the required contradiction in general. The conditional complement of a conditional subset on $1$ need not be on $1$, so the conditional complement operation alone does not appear to resolve this gap. The gap also affects the proofs of \cite[Theorem 3.28, Theorem 4.6 and Theorem 5.10]{Drapeau2016}.
	\end{remark}

	\begin{remark}\label{remark9.21}
		A related issue arises with the notion of a conditionally Hausdorff conditional topological space in \cite[p.~573]{Drapeau2016}. The conditionally Hausdorff property in that work corresponds to the stably Hausdorff property of a stable topological space in \cite[Section 4]{Guo2026}. By \cite[Proposition 4.6]{Guo2026}, the stably Hausdorff property is equivalent to the classical Hausdorff property on a fully hereditarily different stable topological space. In general, the stably Hausdorff property can be vacuous (see \cite[Remark 4.7]{Guo2026}).
		
		Corollary \ref{corollary9.12} and Proposition \ref{lemma9.15} establish direct connections between stable and conditional topologies. The two theories differ in the role that conditional disjointness and conditional complementation play in the definitions and results of \cite{Drapeau2016}.
	\end{remark}

	\begin{remark}
	Jamneshan and Zapata \cite{Jamneshan2017} used special examples of stable topological spaces to interpret the notions and results of \cite{Drapeau2016} within classical set theory. Their treatment retains conditional topology and conditional compactness. In particular, they state that the proofs of \cite[Theorems 5.8 and Corollary 6.8]{Jamneshan2017} draw on \cite[Theorem 3.28 and Theorem 5.10]{Drapeau2016}. Their treatment thus leaves open the difficulties discussed above for conditional compactness.
	\end{remark}

\section{Concluding remarks}\label{section9.3}

Sections \ref{section9.1} and \ref{section9.2} show that stable topology and stable compactness differ from conditional topology and conditional compactness in their underlying notions and tools. Recent work \cite{Guo2024,Guo2026',Guo2025,Mu2025,Tu2026} illustrates how the theory of stable compactness developed in \cite{Guo2026} provides a common framework for a wide range of noncompactness problems in random functional analysis and its applications.

	\section*{Authors and Affiliations}
	
	\noindent Tiexin Guo$^{1,*}$  $\cdot$ Xiaohuan Mu$^{2}$ $\cdot$ Enrico Pasqualetto$^{3}$  $\cdot$ Qiang Tu$^{2}$  $\cdot$ Guang Yang$^{1}$
	
	\medskip
	
	\noindent\makebox[1.2em][l]{\Letter}\ Tiexin Guo\\
	\noindent\makebox[1.2em][l]{}\ tiexinguo@csu.edu.cn\\
	
	\noindent\makebox[1.2em][l]{} Xiaohuan Mu\\
	\noindent\makebox[1.2em][l]{} xiaohuanmu@163.com\\

	\noindent\makebox[1.2em][l]{} Enrico Pasqualetto\\
	\noindent\makebox[1.2em][l]{} enrico.e.pasqualetto@jyu.fi\\
	
	\noindent\makebox[1.2em][l]{} Qiang Tu\\
	\noindent\makebox[1.2em][l]{} qiangtu126@126.com\\
	
	\noindent\makebox[1.2em][l]{} Guang Yang\\
	\noindent\makebox[1.2em][l]{} mathguangyang@163.com\\
	
	\medskip
	
	\noindent $^{1}$ School of Mathematics and Statistics, Central South University, Changsha 410083, Hunan Province, P. R. China
	
	\noindent $^{2}$ School of Mathematics and Statistics, Lingnan Normal University, Zhanjiang 524048, Guangdong Province, P. R. China

	\noindent $^{3}$ Department of Mathematics and Statistics, P.O. Box 35, FI-40014 University of Jyvaskyla, Finland


\begin{thebibliography}{99}
		
	
		
		\bibitem{Drapeau2016}S. Drapeau, A. Jamneshan, M. Karliczek, and M. Kupper, The algebra of conditional sets and the concepts of conditional topology and compactness. J. Math. Anal. Appl. 437 no. 1 (2016), 561--589.
		
		\bibitem{Dunford1958}N. Dunford and J. T. Schwartz, Linear Operators. Interscience, New York (1958).
		
		\bibitem{Filipovic2009}D. Filipovi\'c, M. Kupper, and N. Vogelpoth, Separation and duality in locally $L^0$-convex modules. J. Funct. Anal. 256 no. 12 (2009), 3996--4029.
		
		\bibitem{Guo1992}T. X. Guo, Random metric theory and its applications. Ph.D thesis, Xi'an Jiaotong University, China (1992).
		
		\bibitem{Guo1993}T. X. Guo, A new approach to random functional analysis. In: Proceedings of the first China Postdoctoral Academic Conference, pp. 1150--1154. The China National Defense and Industry Press, Beijing (1993).
		
		
		\bibitem{Guo2010}T. X. Guo, Relations between some basic results derived from two kinds of topologies for a random locally convex module. J. Funct. Anal. 258 no. 9 (2010), 3024--3047.
		
     	\bibitem{Guo2026}T.X. Guo, X.H. Mu, E. Pasqualetto, Q. Tu and G. Yang, Stable topology and stable compactness, arXiv:2610.22185v6, (2026).
		
		\bibitem{Guo2024}T. X. Guo, X. H. Mu, and Q. Tu, The relations among the notions of various kinds of stability and their applications. Banach J. Math. Anal. 18 (2024), 42.
		
		\bibitem{Guo2026'}T.X. Guo, X.H. Mu, and Q. Tu, The random $KKM$ mapping principle and its applications. arXiv:2611.18408v1 (2026).
		
		\bibitem{Guo2025}T. X. Guo, Y. C. Wang, H. K. Xu, X. Z. Yuan, and G. Chen, A noncompact Schauder fixed point theorem in random normed modules and its applications. Math. Ann. 391 (2025), 3863--3911.
		
		\bibitem{Guo2020'}T. X. Guo, E. X. Zhang, Y. C. Wang, and Z. C. Guo, Two fixed point theorems in complete random normed modules and their applications to backward stochastic equations. J. Math. Anal. Appl. 482 no. 2 (2020), 123644.
			
		\bibitem{Guo2021}T. X. Guo, E. X. Zhang, Y. C. Wang, and M. Z. Wu, $L^0$-convex compactness and its applications to random convex optimization and random variational inequalities. Optimization 70 no. 5--no. 6 (2021), 937--971.
				
		\bibitem{Jamneshan2017}A. Jamneshan and J. M. Zapata, On compactness in $L^0$-modules. arXiv:1711.09785 v1 (2017).
		
		\bibitem{Kelley1975}J. L. Kelley, General Topology, Vol.27 of Graduate Texts in Mathematics. Springer, New York (1975).
		
		\bibitem{Koppelberg1989}S. Koppelberg, General Theory of Boolean Algebras, in Handbook of Boolean Algebras, J. Bonk and R. Bonnet eds. North-Holland (1989).
		
		\bibitem{Kusraev1999}A. G. Kusraev and S. S. Kutateladze, Boolean Valued Analysis. Springer, Netherlands (1999).
		
		\bibitem{Mu2025}X. H. Mu, Q. Tu, T. X. Guo, and H. K. Xu, Common fixed point theorems for a commutative family of nonexpansive mappings in complete random normed modules. J. Fixed Point Theory Appl. 27 (2025), 78.
		
		\bibitem{Tu2026}Q. Tu, X. H. Mu, T. X. Guo, and G. Chen, A new complete proof of the random Brouwer fixed point theorem and its implied consequences of unification. J. Fixed Point Theory Appl. 28(2026), 52. 
	
		\bibitem{Wu2022}M. Z. Wu, X. L. Zeng, and S. E. Zhao, On $L^0$-convex compactness in random locally convex modules. J. Math. Anal. Appl. 515 (2022), 126404.
	
	
		
		
		
	\end{thebibliography}
	\end{document}